\documentclass[12pt]{article}
\usepackage[a4paper,margin=1in]{geometry}
\usepackage{amssymb}
\usepackage{amsmath}
\usepackage{amsfonts}
\usepackage{amsthm}
\usepackage{color}
\usepackage{float}
\usepackage[all]{xy}
\usepackage{scalerel}
\usepackage{mathabx}
\usepackage{delimset}
\usepackage{authblk}

\newcommand{\padobinom}{\genfrac{\{}{\}}{0pt}{}}
\newcommand{\qbinom}{\genfrac{[}{]}{0pt}{}}
\def\Sin{\mathop{\mbox{\textup{Sin}}}\nolimits}
\def\Cos{\mathop{\mbox{\textup{Cos}}}\nolimits}

\newcommand{\C}{\mathbb{C}}

\newcommand{\p}{\mathrm{P}}
\newcommand{\pp}{\widehat{\mathrm{P}}}
\newcommand{\D}{\mathcal{D}}
\newcommand{\e}{\mathrm{e}}
\newcommand{\E}{\mathrm{E}}
\newcommand{\cphi}{\overline{\phi}}
\newcommand{\A}{\mathcal{A}}
\newcommand{\lu}{\mathrm{L}}
\newcommand{\T}{\mathrm{T}}
\newcommand{\B}{\mathrm{B}}
\newcommand{\U}{\mathrm{U}}

\newtheorem{theorem}{Theorem}

\newtheorem{definition}{Definition}
\newtheorem{proposition}{Proposition}
\newtheorem{corollary}{Corollary}
\newtheorem{example}{Example}
\newtheorem{notation}{Notation}
\newtheorem{remark}{Remark}

\begin{document}

\title{\textbf{Newton-Type Padovan Calculus: A Three-Point Leibniz Rule and Spectral Applications}}
\author{Can K\i z\i late\c{s}}
\author{Ronald Orozco L\'opez}

\affil{Department of Mathematics, Faculty of Science, Zonguldak B\"ulent Ecevit University, Zonguldak 67100, Turkey}
\affil{cankizilates@gmail.com}

\affil{Department of Mathematics, Universidad de los Andes, 111711, \text{Bogot\'a},  Colombia}
\affil{rj.orozco@uniandes.edu.co}

\maketitle
%\tableofcontents

\begin{abstract}
We show that the Padovan derivative introduced by Diskaya and Menken is incompatible with its associated exponential function. Motivated by this observation, we introduce a Newton-type Padovan derivative based on the Binet representation of the Padovan sequence. We establish a three-point Leibniz rule, reciprocal and quotient formulas, define the associated Padovan exponential function, derive Padovan-Taylor and Padovan-Maclaurin expansions, and construct the corresponding Padovan-Appell polynomial sequences. Several consequences, including Padovan binomial identities and trigonometric functions, are obtained.
\end{abstract}


\section{Introduction and Motivation} 

The construction of differential and operational calculi associated with special sequences has attracted considerable attention during the last decades. Classical examples include the finite operator calculus of Rota and Roman \cite{rota}, the umbral calculus \cite{roman}, and Jackson's $q$-calculus \cite{jackson1,kac}. In all these theories, a sequence of numbers determines a derivative-like operator, an associated exponential function, and a corresponding family of polynomial sequences. 

The concept of a derivative associated with a linear recurrence sequence has its roots in the work of Ward \cite{ward} on recurrence sequences and generalized factorial structures. More recently, the second author revisited and extended this idea in \cite{orozco}, developing a spectral framework in which recurrence sequences give rise to differential-type operators through their Binet representations. More precisely, if 
\[ \U_n=\sum_{j=1}^{r}A_j\lambda_j^n \] 
is a linear recurrence sequence with distinct characteristic roots 
\[ \lambda_1,\ldots,\lambda_r, \] 
then the corresponding $\U$-derivative is obtained from the spectral operators 
\[ \T_{\lambda_j}f(x)=f(\lambda_jx). \] 
The Padovan sequence provides the simplest third-order example currently available within this framework. Its characteristic polynomial 
\[ x^3-x-1 \] 
has three distinct roots and therefore generates three spectral branches. Consequently, the associated calculus exhibits phenomena that do not appear in ordinary differential calculus, Fibonacci-type calculi, or Jackson's $q$-calculus. Recently, Diskaya and Menken \cite{orhan} introduced a Padovan derivative defined by 
\[ \D_\p(x^n)=\p_nx^{n-1}, \qquad n\ge0, \]
where $\{\p_n\}_{n\ge0}$ denotes the Padovan sequence. They also introduced the Padovan exponential function 
\[ \e_\p^x=\sum_{n=0}^{\infty}\frac{x^n}{\p_n!} \] 
and assumed that it satisfies the eigenvalue equation 
\[ \D_\p(\e_\p^{tx})=t\e_\p^{tx}. \] 
However, a direct computation shows that 
\[ \D_\p(1)=\frac1x, \] 
which immediately implies 
\[ \D_\p(\e_\p^{tx}) = \frac1x+t\e_\p^{tx}. \] 
Hence the Padovan exponential is not an eigenfunction of the published Padovan derivative. This reveals an incompatibility between the operator and its associated exponential function and shows that they do not form a coherent Newton-type calculus. The purpose of the present paper is therefore twofold. First, we establish the above inconsistency rigorously. Second, we construct the Padovan instance of the general $\U$-derivative theory introduced in \cite{orozco}. A key observation is that the extension of the Padovan sequence to negative indices, introduced by Falcon \cite{falcon}, satisfies 
\[ \p_{-1}=0. \] 
From the viewpoint of the $\U$-derivative framework, this suggests that the natural coefficient associated with the monomial $x^n$ should be $\p_{n-1}$ rather than $\p_n$. This spectral shift places the value $\p_{-1}=0$ at the origin of the calculus and allows constants to belong naturally to the kernel of the corresponding operator. 

Guided by this principle, we introduce a spectral Padovan derivative based on the Binet representation of the Padovan sequence. The resulting operator satisfies \[ \D_\p(x^n)=\p_{n-1}x^{\,n-1}, \] annihilates constants without the need for ad hoc modifications, and admits a Padovan exponential eigenfunction. 

Among all examples presently known within the $\U$-derivative framework, the Padovan case is the first whose characteristic polynomial has degree three. Consequently, it is also the first example in which multiplication is governed by three interacting spectral branches. This leads naturally to a genuine three-point Leibniz rule, which may be viewed as a third-order analogue of the ordinary Leibniz rule and of the product formulas arising in $q$-calculus. 

The resulting theory shares several features with classical Newton-type calculi while possessing a markedly different algebraic structure. In particular, we establish reciprocal and quotient rules, investigate periodic functions adapted to the spectral structure of the operator, construct a Padovan exponential function, obtain a Hadamard factorization theorem, introduce Padovan binomial polynomials, and develop Padovan translation, Taylor, and Maclaurin formulas. 

Finally, using the Padovan exponential eigenfunction and the Padovan-Maclaurin expansion, we define and characterize the corresponding Padovan-Appell polynomial sequences. In this framework, the generating function, the lowering property, the Padovan factorials, and the Padovan exponential arise as consequences of a single coherent Newton-type structure. 

The paper is organized as follows. In Section~2 we show why the previously introduced Padovan derivative is incompatible with its associated exponential function. In Section~3 we review the Padovan sequence, its extension to negative indices, and the associated combinatorial quantities. Section~4 introduces the spectral Padovan derivative and establishes its basic properties. Sections~5 and~6 develop product, reciprocal, quotient, and periodic-function rules. Section~7 is devoted to the Padovan exponential function and its analytic properties. Section~8 introduces Padovan binomial polynomials and corresponding Newton--Pascal identities. Sections~9 and~10 develop Padovan trigonometric functions together with Padovan--Taylor and Padovan--Maclaurin expansions. Section~11 establishes the theory of Padovan--Appell polynomials associated with the Newton-type Padovan calculus. Finally, Section~12 presents the conclusions.

\section{Why the Original Padovan Derivative is Unsatisfactory} 

In \cite{orhan}, the Padovan derivative is defined by 
\begin{equation} 
D_\p(x^n)=\p_nx^{n-1}, \qquad n\ge 0, 
\end{equation} 
and the Padovan exponential function is given by 
\begin{equation} 
\e_\p^{x}=\sum_{n=0}^{\infty}\frac{x^n}{\p_n!}, 
\end{equation} 
where 
\[ \p_n!=\p_1\p_2\cdots \p_n. \] 
The authors further assume that 
\[ D_\p(\e_\p^{tx}) = t\,\e_\p^{tx}. \] 
The following result shows that this identity does not follow from the published definitions. \begin{proposition} 
For the Padovan derivative defined by 
\[ D_\p(x^n)=\p_nx^{n-1}, \] 
one has 
\[ D_\p(1)=\frac{1}{x}. \] 
\end{proposition} 
\begin{proof} 
Taking \(n=0\) in the defining relation, 
\[ D_\p(1) = D_\p(x^0) = \p_0x^{-1}. \] 
Since \(\p_0=1\), 
\[ D_\p(1)=\frac{1}{x}. \] 
\end{proof} 

\begin{theorem}\label{theo_uns_der}
The Padovan exponential function introduced in \cite{orhan} satisfies 
\begin{equation} 
D_P\!\bigl(\e_\p^{tx}\bigr) = \frac1x+t\,\e_\p^{tx}. 
\end{equation} 
Consequently, 
\begin{equation} 
D_\p\!\bigl(\e_\p^{tx}\bigr) \neq t\,\e_\p^{tx}. 
\end{equation} 
\end{theorem} 
\begin{proof} 
Using the definition of the Padovan exponential, 
\[ \e_\p^{tx} = \sum_{n=0}^{\infty} \frac{(tx)^n}{\p_n!}, \] 
we obtain 
\[ D_P(\e_\p^{tx}) = \sum_{n=0}^{\infty} \frac{t^n}{\p_n!} D_\p(x^n). \] 
Using the defining relation of the derivative, 
\[ D_\p(\e_\p^{tx}) = \sum_{n=0}^{\infty} \frac{t^n\p_n}{\p_n!} x^{n-1}. \] 
Separating the term \(n=0\), 
\[ D_\p(\e_\p^{tx}) = \frac{1}{x} + \sum_{n=1}^{\infty} \frac{t^n}{\p_{n-1}!} x^{n-1}. \] 
Setting \(m=n-1\), 
\[ D_\p(\e_\p^{tx}) = \frac1x + t\sum_{m=0}^{\infty} \frac{(tx)^m}{\p_m!}. \] 
Hence 
\[ D_\p(\e_\p^{tx}) = \frac1x+t\,\e_\p^{tx}. \] 
Since \(1/x\neq0\), the claimed eigenvalue equation cannot hold. 
\end{proof}

\section{The Padovan Sequence} 

The Padovan sequence is defined by the third-order recurrence relation 
\begin{equation} 
\p_{n+3}=\p_{n+1}+\p_n, \qquad n\geq0, 
\end{equation} 
with initial conditions 
\[ \p_0=\p_1=\p_2=1. \] 
The first terms are 
\[ 1,1,1,2,2,3,4,5,7,9,\ldots \] 
Its characteristic polynomial is 
\begin{equation} 
p(x)=x^3-x-1. 
\end{equation} 
Let 
\(\varphi,\phi,\cphi \) denote the three distinct roots of $p(x)$, where $\varphi$ is the unique positive real root and $\phi,\cphi$ form a pair of complex conjugates. Since the roots are simple, the Padovan numbers admit the Binet-type representation 
\begin{equation}\label{eqn_binet} 
\p_n = A\varphi^n + B\phi^n + C\cphi^{\,n}, \qquad n\in\mathbb Z, 
\end{equation} 
where 
\begin{equation} 
A= \frac{\varphi^4} {(\varphi-\phi)(\varphi-\cphi)} = \frac{\varphi^4} {3\varphi^2-1}, \end{equation} 
\begin{equation} 
B= \frac{\phi^4} {(\phi-\varphi)(\phi-\cphi)} = \frac{\phi^4} {3\phi^2-1}, 
\end{equation} 
and 
\begin{equation} 
C= \frac{\cphi^{\,4}} {(\cphi-\varphi)(\cphi-\phi)} = \frac{\cphi^{\,4}} {3\cphi^{\,2}-1}. \end{equation} 
The following identities will play an essential role in the sequel. 
\begin{proposition} 
The coefficients $A$, $B$ and $C$ satisfy 
\begin{equation} 
A+B+C=1, 
\end{equation} 
\begin{equation} 
A\varphi+B\phi+C\cphi=1, 
\end{equation} 
and 
\begin{equation}\label{eqn_ABC3} 
\frac{A}{\varphi} + \frac{B}{\phi} + \frac{C}{\cphi} = 0. 
\end{equation} 
\end{proposition} 
\begin{proof} 
The first two identities follow from the initial conditions $\p_0=\p_1=1$. For the third identity, the Binet representation evaluated at $n=-1$ gives 
\[ 
\p_{-1} = \frac{A}{\varphi} + \frac{B}{\phi} + \frac{C}{\cphi}. \] 
Since $\p_{-1}=0$ (see Eq.~\ref{eqn:negativePadovan}), the result follows. 
\end{proof} 

\subsection{Negative-index Padovan numbers} 

To develop a Newton-type calculus associated with the Padovan sequence, it is necessary to extend the sequence to negative indices. Following Falcon \cite{falcon}, the negative-index Padovan numbers are defined recursively by 
\begin{equation} 
\p_{-n} = \p_{-n+3} - \p_{-n+1}, \qquad n\geq1. 
\end{equation} 
The first values are 
\begin{equation}\label{eqn:negativePadovan}
\p_{-1}=0, \qquad \p_{-2}=1, \qquad \p_{-3}=0, \qquad 
\p_{-4}=0, \qquad \p_{-5}=1. 
\end{equation} 
The value $\p_{-1}=0$ is particularly important, since it allows the construction of a Padovan derivative that annihilates constants naturally. For later convenience, we rewrite the recurrence in the equivalent form 
\begin{equation} 
\p_{n+2} = \p_n+\p_{n-1}, \qquad n\geq0. 
\end{equation} 

\subsection{Padovan factorials and binomial coefficients} 

Motivated by the shift appearing in the negative-index extension, we introduce the Padovan factorial \begin{equation} 
\pp_n! = 
\begin{cases} 
1, & n=0; \\
\p_0\p_1\p_2\cdots \p_{n-1}, & n\geq1. 
\end{cases} 
\end{equation} 
Observe that 
\[ \pp_{n+1}! = \p_n\,\pp_n!. \] 
Using this factorial, we define the Padovan binomial coefficients by 
\begin{equation} 
\padobinom{n}{k}_{\pp} = \frac{\pp_n!} {\pp_k!\,\pp_{n-k}!}, \qquad 0\leq k\leq n, 
\end{equation} 
and 
\[ \padobinom{n}{k}_{\pp}=0, \qquad n<k. \] 
These coefficients will govern the Padovan translation operator, Padovan-Taylor expansions, and Padovan-Appell polynomial sequences constructed later in the paper.

\section{Spectral definition of the Padovan Derivative}

\begin{definition}\label{def_pado-diff}
The Padovan derivative $\mathcal{D}_{\mathrm{P}}$ is defined for $x \neq 0$ by
\begin{equation}
\mathcal{D}_{\mathrm{P}} = \frac{1}{x}\left(\frac{A}{\varphi}\mathrm{T}_{\varphi} + \frac{B}{\phi}\mathrm{T}_{\phi} + \frac{C}{\bar{\phi}}\mathrm{T}_{\bar{\phi}}\right),
\end{equation}
where $\mathrm{T}_{\alpha}f(x) = f(\alpha x)$. When $f$ is differentiable at the origin, $\mathcal{D}_{\mathrm{P}}f(0)$ is defined by continuity as
\[
\mathcal{D}_{\mathrm{P}}f(0) := \lim_{x \to 0} \mathcal{D}_{\mathrm{P}}f(x) = f'(0),
\]
where the last equality follows from Proposition~2 ($A + B + C = 1$).
\end{definition}

\begin{theorem}\label{theo_der_power}
For all $n\geq0$
    \begin{equation}
        \D_\p x^n=\p_{n-1}x^{n-1}.
    \end{equation}
\end{theorem}
\begin{proof}
By using the Definition \ref{def_pado-diff}, we have for $n\geq1$
    \begin{align*}
        \D_\p x^n&=\frac{1}{x}\left(\frac{A}{\varphi}\T_{\varphi}+\frac{B}{\phi}\T_{\phi}+\frac{C}{\cphi}\T_{\cphi}\right)x^n\\
        &=(A\varphi^{n-1}+B\phi^{n-1}+C\cphi^{n-1})x^{n-1}\\
        &=\p_{n-1}x^{n-1}.
    \end{align*}
If $n=0$, then by Eq.(\ref{eqn_ABC3})
\begin{align*}
    \D_\p(1)&=\frac{1}{x}\left(\frac{A}{\varphi}\T_{\varphi}+\frac{B}{\phi}\T_{\phi}+\frac{C}{\cphi}\T_{\cphi}\right)(1)\\
    &=\frac{1}{x}\left(\frac{A}{\varphi}+\frac{B}{\phi}+\frac{C}{\cphi}\right)=\frac{1}{x}(0)=0.
\end{align*}
\end{proof}

\begin{theorem}\label{theo_derN}
For $k\geq0$
    \begin{equation}
        \D_\p^k\,x^n=
        \begin{cases}
            \frac{\pp_n!}{\pp_{n-k}!}x^{n-k},&\text{ if }0\leq k\leq n;\\
            0,&\text{ if }k>n.
        \end{cases}
    \end{equation}
\end{theorem}

\begin{theorem}
For any functions $f$ and $g$ and for all $a,b\in\C$, 
    \begin{equation}
        \D_\p(a f(x)+b g(x))=a\D_\p f(x)+b\D_\p g(x).
    \end{equation}
\end{theorem}
\begin{proof}
    This follows quite straightforwardly from the linearity properties of the operator $\T_\alpha$
\end{proof}

\section{Product rule for the Padovan derivative}

\begin{notation}
For a function $f$, write $\T_\alpha f:=f(\alpha x)$ for
$\alpha\in\{\varphi,\phi,\cphi\}$, so that Definition~1 reads
\begin{equation*}
  \D_\p f=\frac1x\bigl(c_\varphi \T_\varphi f+c_\phi \T_\phi f+c_{\cphi} \T_{\cphi} f\bigr).
\end{equation*}
By Eq.~(\ref{eqn_ABC3}) and the definitions of $A,B,C$,
\begin{equation}\label{eqn_ABC4}
  c_\varphi+c_\phi+c_{\cphi}=0,\qquad
  c_\gamma=\frac{\gamma^{3}}{(\gamma-\alpha)(\gamma-\beta)}
  \quad\bigl(\{\alpha,\beta,\gamma\}=\{\varphi,\phi,\cphi\}\bigr).
\end{equation}
\end{notation}

The following results are taken from \cite{orozco}.
\begin{theorem}[\textbf{General Leibniz rule}]\label{theo_GLR}
For all functions $f,g$ and all $\alpha,\beta\in\{\varphi,\phi,\cphi\}$
(equal or not),
\begin{equation}\label{eqn_GLR}
  \D_\p(fg)=\T_\alpha f\,\D_\p g+\T_\beta g\,\D_\p f
  +\frac1x\!\!\sum_{\mu\in\{\varphi,\phi,\cphi\}}\!\! c_\mu\,(\T_\mu f-\T_\alpha f)(\T_\mu g-\T_\beta g).
\end{equation}
\end{theorem}

\begin{corollary}\label{coro_PR}
If $\alpha\neq\beta$ and $\gamma$ is the remaining root
(i.e.\ $\{\alpha,\beta,\gamma\}=\{\varphi,\phi,\cphi\}$), then
\begin{equation}
  \D_\p(fg)=\T_\alpha f\,\D_\p g+\T_\beta g\,\D_\p f+\gamma^{3}\,x\,(D_{\gamma,\alpha}f)(D_{\gamma,\beta}g),
\end{equation}
where
\begin{equation}
  D_{s,t}f(x)=\frac{f(sx)-f(tx)}{(s-t)x}.
\end{equation}
This gives six identities, one for each ordered pair $(\alpha,\beta)$ with $\alpha\neq\beta$.
\end{corollary}

The six identities of the Corollary are
\begin{align}
\D_\p(fg)&=T_\varphi f\,\D_\p g+T_\phi g\,\D_\p f
  +\cphi^{\,3}\,x\,(D_{\cphi,\varphi}f)(D_{\cphi,\phi}g),\\
\D_\p(fg)&=T_\varphi f\,\D_\p g+T_{\cphi} g\,\D_\p f
  +\phi^{3}\,x\,(D_{\phi,\varphi}f)(D_{\phi,\cphi}g), \\
\D_\p(fg)&=T_\phi f\,\D_\p g+T_\varphi g\,\D_\p f
  +\cphi^{\,3}\,x\,(D_{\cphi,\phi}f)(D_{\cphi,\varphi}g), \\
\D_\p (fg)&=T_\phi f\,\D_\p g+T_{\cphi} g\,\D_\p f
  +\varphi^{3}\,x\,(D_{\varphi,\phi}f)(D_{\varphi,\cphi}g), \\
\D_\p(fg)&=T_{\cphi} f\,\D_\p g+T_\varphi g\,\D_\p f
  +\phi^{3}\,x\,(D_{\phi,\cphi}f)(D_{\phi,\varphi}g), \\
\D_\p(fg)&=T_{\cphi} f\,\D_\p g+T_\phi g\,\D_\p f
  +\varphi^{3}\,x\,(D_{\varphi,\cphi}f)(D_{\varphi,\phi}g). 
\end{align}

\begin{theorem}[\textbf{Reciprocal rule}]\label{theo_RR}
Let $\T_\varphi f,\T_\phi f,\T_{\cphi} f\neq0$. If $\alpha\neq\beta$ and $\gamma$ is the remaining root, then
\begin{equation}\label{eqn_RR}
  \D_\p\!\left(\frac1f\right)=-\frac{\D_\p f}{\T_\alpha f \T_\beta f}
  +\gamma^{3}\,x\,\frac{(D_{\alpha,\gamma}f)(D_{\beta,\gamma}f)}{\T_\varphi f \T_\phi f \T_{\cphi}f}.
\end{equation}
\end{theorem}

\begin{proof}
Let $h=1/f$. Then $fh=1$ and $\D_\p(1)=0$ (Theorem \ref{theo_der_power} with $n=0$). The Corollary
with $g=h$ gives
\[
0=\T_\alpha f\,\D_\p h+\T_\beta h\,\D_\p f+\gamma^3x\,(D_{\gamma,\alpha}f)(D_{\gamma,\beta}h),
\qquad \T_\beta h=\frac1{\T_\beta f}.
\]
Since
$D_{\gamma,\beta}h=\dfrac{1/\T_\gamma f-1/\T_\beta f}{(\gamma-\beta)x}=-\dfrac{D_{\gamma,\beta}f}{\T_\gamma f \T_\beta f}$,
\[
\T_\alpha f\,\D_\p h=-\frac{\D_\p f}{\T_\beta f}+\gamma^3x\,\frac{(D_{\gamma,\alpha}f)(D_{\gamma,\beta}f)}{\T_\gamma f \T_\beta f}.
\]
Divide by $\T_\alpha f$ and use $D_{s,t}=D_{t,s}$.
\end{proof}

\begin{corollary}[\textbf{Quotient rule}]\label{coro_QR}
Under the hypotheses of Theorem~6,
\begin{equation}\label{eqn_QR}
  \D_\p\!\left(\frac gf\right)=\frac{\T_\alpha f\,\D_\p g-\T_\alpha g\,\D_\p f}{\T_\alpha f \T_\beta f}
  +\gamma^{3}\,x\,\frac{(D_{\beta,\gamma}f)\bigl(\T_\alpha g\,D_{\alpha,\gamma}f-\T_\alpha f\,D_{\alpha,\gamma}g\bigr)}{\T_\varphi f \T_\phi f \T_{\cphi} f}.
\end{equation}
\end{corollary}

\begin{proof}
Apply the Corollary \ref{coro_PR} to $g\cdot(1/f)$ with the pair $(\alpha,\beta)$:
\[
\D_\p\!\left(\frac gf\right)=\T_\alpha g\,\D_\p\!\left(\frac1f\right)+\frac{\D_p g}{\T_\beta f}
-\gamma^3x\,\frac{(D_{\gamma,\alpha}g)(D_{\gamma,\beta}f)}{\T_\gamma f \T_\beta f}.
\]
Insert Eq.(\ref{eqn_RR}). The non-crossed terms combine into
$\dfrac{\T_\alpha f \D_\p g -g_\alpha \D_\p f}{\T_\alpha f \T_\beta f}$, and the crossed ones into
$\dfrac{\gamma^3x\,D_{\beta,\gamma}f}{\T_\beta f \T_\gamma f}\Bigl(\dfrac{\T_\alpha g D_{\alpha,\gamma}f}{\T_\alpha f}-D_{\alpha,\gamma}g\Bigr)$, which is the last term of Eq.(\ref{eqn_QR}).
\end{proof}

\section{Product rule for periodic functions}

\begin{definition}
A function $f(x)$ is $(\alpha,\beta)$-periodic if $f(\alpha x)=f(\beta x)$.
\end{definition}

\begin{remark}
If $f(x)=\sum_{n\ge0}a_nx^n$ is analytic at $0$, then
$f(\alpha x)=f(\beta x)$ forces $a_n(\alpha^n-\beta^n)=0$ for all $n$. Since
the quotients of distinct roots of $x^3-x-1$ are not roots of unity, this gives
$a_n=0$ for $n\ge1$, so $f$ is constant. Hence
Corollary~\ref{cor:periodic} is only informative for non-analytic functions.
\end{remark}

Nevertheless, many non-analytic $(\alpha,\beta)$-periodic functions exist, as the following examples show.
\begin{example} 
Let $\{\alpha,\beta,\gamma\}=\{\varphi,\phi,\overline{\phi}\}$ and consider 
\[ f(x)= 
\begin{cases} 1,& x=0,\\ 0,& x\neq 0. 
\end{cases} 
\] 
Then 
\[ f(\alpha x)=f(\beta x) \] 
for every $x$, since the only point mapped simultaneously to $0$ under the dilations $x\mapsto \alpha x$ and $x\mapsto \beta x$ is $x=0$. Hence $f$ is $(\alpha,\beta)$-periodic. 
\end{example}

\begin{example} 
Let \[ q=\frac{\alpha}{\beta}, \qquad \alpha\neq\beta, \] and define \[ f(x)=\sin\!\left( \frac{2\pi\log |x|}{\log |q|} \right), \qquad x\neq 0. \] Then \[ f(qx)=f(x). \] Since \[ \alpha x=q(\beta x), \] it follows that \[ f(\alpha x)=f(\beta x), \] and therefore $f$ is $(\alpha,\beta)$-periodic. 
\end{example}

\begin{example} 
Let 
\[ h:\mathbb{R}\to\mathbb{C} \] 
be any periodic function of period $1$ and define 
\[ f(x) = h\!\left( \frac{\log |x|}{\log |\alpha/\beta|} \right), \qquad x\neq 0. \] 
Then 
\[ f(\alpha x)=f(\beta x). \] 
Indeed, 
\[ \frac{\log |\alpha x|} {\log |\alpha/\beta|} = 1+ \frac{\log |\beta x|} {\log |\alpha/\beta|}, \]
and the periodicity of $h$ yields 
\[ f(\alpha x)=f(\beta x). \] 
Hence every $1$-periodic function on $\mathbb R$ produces an $(\alpha,\beta)$-periodic function.
\end{example}

\begin{corollary}\label{cor:periodic}
Let $\{\alpha,\beta,\gamma\}=\{\varphi,\phi,\cphi\}$ and let $f$ be
$(\alpha,\beta)$-periodic. Then, for every
function $g$,
\begin{equation}\label{eq:cor-periodic}
  \D_\p(fg)=T_\alpha f\,\D_\p g+T_\gamma g\,\D_\p f .
\end{equation}
In particular, if $g$ is $(\alpha,\beta)$-periodic, then
$\D_\p(fg)=T_\gamma f\,\D_\p g+T_\alpha g\,\D_\p f$.
\end{corollary}
\begin{proof}
Put $F:=f(\alpha x)=f(\beta x)$. By Definition~1,
\begin{align*}
x\,\D_\p(fg)&=c_\alpha F\,g(\alpha x)+c_\beta F\,g(\beta x)+c_\gamma f(\gamma x)\,g(\gamma x),\\
x\,T_\alpha f\,\D_\p g&=F\big[c_\alpha g(\alpha x)+c_\beta g(\beta x)+c_\gamma g(\gamma x)\big],\\
x\,T_\gamma g\,\D_\p f&=g(\gamma x)\big[(c_\alpha+c_\beta)F+c_\gamma f(\gamma x)\big]
=c_\gamma\,g(\gamma x)\big[f(\gamma x)-F\big],
\end{align*}
where the last equality uses $c_\alpha+c_\beta=-c_\gamma$, which is Eq.~(13).
Adding the last two lines, the terms $\pm c_\gamma F\,g(\gamma x)$ cancel and
the first line remains. Dividing by $x$ gives \eqref{eq:cor-periodic}.
\end{proof}

\begin{remark}
The corollary is Theorem~\ref{theo_GLR} for a suitable choice of indices. Since
$D_{\alpha,\beta}f=0$, the cross term vanishes.
\end{remark}

\begin{remark}
It is not enough for both $f$ and $g$ to be $(\alpha,\beta)$-periodic
if the formula is written with $\T_\beta g$. In that case,
\[
\D_\p(fg)-\big(T_\alpha f\,\D_\p g+T_\beta g\,\D_\p f\big)
=\frac{c_\gamma}{x}\big(f(\gamma x)-f(\alpha x)\big)\big(g(\gamma x)-g(\alpha x)\big),
\]
which does not vanish in general.
\end{remark}

\begin{corollary}[Reciprocal rule for periodic functions]\label{cor:inv-periodic}
Let $\{\alpha,\beta,\gamma\}=\{\varphi,\phi,\cphi\}$ and let $f$ be
$(\alpha,\beta)$-periodic with $f(\varphi x)\,f(\phi x)\,f(\cphi x)\neq0$.
Then
\begin{equation}\label{eq:inv-periodic}
  \D_\p\!\left(\frac1f\right)=-\,\frac{\D_\p f}{T_\alpha f\;T_\gamma f}.
\end{equation}
\end{corollary}
\begin{proof}
Apply Corollary~\ref{cor:periodic} to the product $f\cdot\frac1f=1$, with $f$
as the $(\alpha,\beta)$-periodic factor and $g=1/f$:
\[
0=\D_\p(1)=T_\alpha f\,\D_\p\!\left(\tfrac1f\right)+T_\gamma\!\left(\tfrac1f\right)\D_\p f
=T_\alpha f\,\D_\p\!\left(\tfrac1f\right)+\frac{\D_\p f}{T_\gamma f}.
\]
Here $\D_\p(1)=0$ by Theorem~2 with $n=0$. Since $\T_\alpha f\neq0$, solving for
$\D_\p(1/f)$ gives \eqref{eq:inv-periodic}.
\end{proof}

\begin{corollary}[Quotient rule for periodic denominators]\label{coro_quot-periodic}
Under the hypotheses of Corollary~\ref{cor:inv-periodic}, for every function $g$,
\begin{equation}\label{eqn_quot-periodic}
  \D_\p\!\left(\frac gf\right)=
  \frac{T_\gamma f\,\D_\p g-T_\gamma g\,\D_\p f}{T_\alpha f\;T_\gamma f}.
\end{equation}
\end{corollary}
\begin{proof}
Since $f(\alpha x)=f(\beta x)\neq0$, the function $1/f$ is also
$(\alpha,\beta)$-periodic. Apply Corollary~\ref{cor:periodic} to the product
$\frac1f\cdot g$ with $\frac1f$ as the periodic factor, and then use
\eqref{eq:inv-periodic}:
\[
\D_\p\!\left(\frac gf\right)
=T_\alpha\!\left(\tfrac1f\right)\D_\p g+T_\gamma g\,\D_\p\!\left(\tfrac1f\right)
=\frac{\D_\p g}{T_\alpha f}-\frac{T_\gamma g\,\D_\p f}{T_\alpha f\,T_\gamma f}.
\]
Putting both terms over the common denominator $\T_\alpha f\,T_\gamma f$ gives Eq.(\ref{eqn_quot-periodic}).
\end{proof}

\begin{remark}
Both formulas are the specializations of Theorem~6 and Corollary~2 in which the cross term vanishes. Specifically, replacing the triple $(\alpha,\beta,\gamma)$ by $(\alpha,\gamma,\beta)$ in Eq.~(33) makes the factor $\mathrm{D}_{\alpha,\beta}f$ vanish, yielding Eq.~(36); similarly, replacing $(\alpha,\beta,\gamma)$ by $(\gamma,\alpha,\beta)$ in Eq.~(34) makes $\mathrm{D}_{\alpha,\beta}f$ vanish, yielding Eq.~(37). They are the Padovan analogues of $(1/f)' = -f'/f^2$ and $(g/f)' = (fg' - gf')/f^2$, with the dilation $\mathrm{T}_{\gamma}$ in the numerator and $\mathrm{T}_{\alpha}\mathrm{T}_{\gamma}$ in the denominator.
\end{remark}

\begin{remark}
If $g$ is also $(\alpha,\beta)$-periodic, then $g/f$ is
$(\alpha,\beta)$-periodic and \eqref{eqn_quot-periodic} still holds unchanged.
If instead only $g$ is periodic and $f$ is arbitrary, the cross term of
Corollary~\ref{coro_QR} does not vanish in general, so no formula of this
simple type is available.
\end{remark}

\section{The Padovan Exponential Function}

\subsection{Definition}

\begin{theorem}\label{theo_PDE}
The solution of the equation
\begin{equation}\label{eqn_eigen}
    \D_{\p}f(x)=\lambda f(x),
\end{equation}
with initial value problem $f(0)=1$, is
\begin{equation}
    f(x)=\sum_{n=0}^{\infty}\lambda^n\frac{x^n}{\pp_n!}.
\end{equation}
\end{theorem}
\begin{proof} 
Let $f(x)=\sum_{n=0}^{\infty} a_n x^n$ be analytic at the origin. By Theorem \ref{theo_der_power}, $\D_\p(x^n)=\p_{n-1}x^{n-1}$, $n\geq 0$.
Hence $\D_\p f(x) = \sum_{n=1}^{\infty}a_n\p_{n-1}x^{n-1}.$ After the change of index \(n\mapsto n+1\), this becomes 
\[ \D_\p f(x) = \sum_{n=0}^{\infty}\p_n a_{n+1}x^n. \] 
Therefore, the eigenvalue equation $\D_\p f(x)=\lambda f(x)$
is equivalent to $\sum_{n=0}^{\infty}\p_n a_{n+1}x^n = \lambda \sum_{n=0}^{\infty}a_nx^n$. Comparing coefficients of equal powers of \(x\), we obtain $\p_n a_{n+1}=\lambda a_n$, $n\geq0$, and hence 
$a_{n+1}=\lambda/\p_na_n.$
Iterating this recurrence gives 
\[ a_n = \frac{\lambda^n} {\p_0\p_1\cdots \p_{n-1}}a_0 = \frac{\lambda^n}{\pp_n!}a_0, \qquad n\geq1. \] 
Since the initial condition \(f(0)=1\) implies \(a_0=1\), it follows that 
\[ f(x) = \sum_{n=0}^{\infty} \frac{\lambda^n x^n}{\pp_n!}. 
\] 
Moreover, since the recurrence $a_{n+1}=\lambda/\p_na_n$ determines every coefficient uniquely from \(a_0\), the analytic solution satisfying \(f(0)=1\) is unique. 
\end{proof}

\begin{definition}\label{def_exp-pado}
We define the Padovan exponential function $\E_\p(x)$ by
\begin{equation}
    \E_\p(x)=\sum_{n=0}^{\infty}\frac{x^n}{\pp_n!}.
\end{equation}
\end{definition}

\subsection{Relationship with the old Padovan exponential}

\begin{theorem}
    \begin{equation}
        \E_\p(x)=1+x\e_\p^x.
    \end{equation}
\end{theorem}
\begin{proof}
As $\pp_n!=\p_{n-1}!$, then the Pado--exponential function $\e_p^x$ is therefore a shift of the function $\E_\p(x)$
\begin{align*}
    \E_\p(x)&=1+\sum_{n=1}^{\infty}\frac{x^n}{\p_0\p_1\cdots\p_{n-1}}\\
    &=1+x\sum_{m=0}^{\infty}\frac{x^m}{\p_1\p_2\cdots\p_m}\\
    &=1+x\e_\p^x.
\end{align*}
\end{proof}

\subsection{Analytic properties}

\begin{theorem}[\textbf{Hadamard product of $\E_\p$}]\label{thm:hadamard}
The function $\E_\p(x)=\sum_{n\ge 0}x^n/\pp_n!$ is entire of order $0$.
It has infinitely many zeros $z_1,z_2,\dots$, counted with multiplicity and
ordered by non-decreasing modulus, all of them nonzero, and
\begin{equation}\label{eqn_hadamard}
  \E_\p(x)=\prod_{k=1}^{\infty}\Bigl(1-\frac{x}{z_k}\Bigr),\qquad x\in\mathbb{C},
\end{equation}
where the product converges absolutely and uniformly on compact sets, and $\sum_k |z_k|^{-s}<\infty$ for every $s>0$. Moreover, $E_P$ has no zeros in
$[0,\infty)$ nor in the disc $|x|<\tfrac12$.
\end{theorem}

\begin{proof}
\emph{Step 1: growth of $\pp_n!$.}
By Eq.~(\ref{eqn_binet}), $\p_k=A\varphi^k+B\phi^k+C\cphi^k$ with $A>0$. The roots of
$x^3-x-1$ have product $1$, so $|\phi|^2\varphi=1$, hence $|\phi|=\varphi^{-1/2}<1$.
Therefore $\p_k=A\varphi^k\,(1+O(\varphi^{-k}))$ and
\[
  \ln \p_k=k\ln\varphi+\ln A+O(\varphi^{-k}).
\]
Summing over $0\le k\le n-1$ and using that $\sum_k\varphi^{-k}$ converges,
\begin{equation}\label{eqn_growth}
  \ln \pp_n!=\sum_{k=0}^{n-1}\ln \p_k=\frac{\ln\varphi}{2}\,n(n-1)+n\ln A+O(1).
\end{equation}

\emph{Step 2: order $0$.}
Write $a_n=1/\pp_n!$. By Eq.(\ref{eqn_growth}),
$\ln(1/a_n)=\tfrac12(\ln\varphi)\,n^2+O(n)$, so $|a_n|^{1/n}\to0$ and $\E_\p$ is entire. Its order is
\[
  \rho=\limsup_{n\to\infty}\frac{n\ln n}{\ln(1/|a_n|)}=0 .
\]

\emph{Step 3: infinitely many zeros.} If $\mathrm{E}_{\mathrm{P}}$ had finitely many zeros, Hadamard's factorization theorem (see \cite[Theorem~2.7.1]{boas}) with $\rho = 0$ would give $\mathrm{E}_{\mathrm{P}} = Q e^{c}$ with $Q$ a polynomial and $c$ a constant, so $\mathrm{E}_{\mathrm{P}}$ would be a polynomial. This is impossible because $a_n > 0$ for all $n$. Also $\mathrm{E}_{\mathrm{P}}(0) = 1$, so $0$ is not a zero.

\emph{Step 4: the product.} An entire function of order $\rho < 1$ has genus $0$, and its zeros satisfy $\sum_k |z_k|^{-s} < \infty$ for every $s > \rho$ (see \cite[Chapter~2]{boas}). Hadamard's factorization theorem then gives $\mathrm{E}_{\mathrm{P}}(x) = \mathrm{E}_{\mathrm{P}}(0)\prod_k (1 - x/z_k)$, and $\mathrm{E}_{\mathrm{P}}(0) = 1$.

\emph{Step 5: zero-free regions.}
For $x\ge0$, all terms of the series are nonnegative, so $\E_\p(x)\ge1$. Since $\p_k\ge1$, we have $0<a_n\le1$. For $|x|<\tfrac12$,
\[
  |\E_\p(x)-1|\le\sum_{n\ge1}|x|^n=\frac{|x|}{1-|x|}<1 .
\]
\end{proof}

\begin{corollary}
For $\lambda\neq0$, $\E_\p(\lambda x)=\prod_{k\ge1}\bigl(1-\lambda x/z_k\bigr)$.
In particular, $1/\E_\p$ is meromorphic but not entire, so the reciprocal and quotient rules for $\D_\p$ require $\E_\p(\alpha x)\neq0$, $\alpha\in\{\varphi,\phi,\cphi\}$, at the points considered.
\end{corollary}

\begin{remark}[Comparison with the $q$-case]
For the Jackson exponential $\E_q(x)=(-x;q)_\infty$ the zeros are explicit, $z_k=-q^{-k}$, and \eqref{eqn_hadamard} is the product formula itself. For $\E_\p$ the zeros are not explicit: the ratio $\p_n$ of consecutive coefficients is a sum of three geometric sequences, and $\D_\p\E_\p=\E_\p$ is a three-term dilation equation,
so there is no one-step iteration leading to a product. Since
$\p_k\approx A\varphi^k$, $\E_\p$ resembles a partial theta function with $q=1/\varphi$, which has no closed product formula either.
\end{remark}

%\begin{remark}[Numerical evidence]
%The zeros below were computed as roots of Taylor polynomials of $E_P$
%(high-precision arithmetic); they illustrate, and do not prove, the behavior of
%the zeros.
%\[
%\begin{array}{c|c|c}
%k & z_k & |z_k|\\ \hline
%1,2   & 0.2426\pm1.2310\,i   & 1.2546\\
%3     & -1.2945              & 1.2945\\
%4,5   & -0.0994\pm2.3578\,i  & 2.3599\\
%6,7   & -0.6216\pm4.6529\,i  & 4.6942\\
%8     & -4.7614              & 4.7614\\
%9,10  & -2.4362\pm9.2414\,i  & 9.5571\\
%11    & -16.7176             & 16.7176\\
%12,13 & -7.1651\pm17.9087\,i & 19.2888
%\end{array}
%\]
%The next real zeros are approximately $-58.65$, $-205.73$, $-723.97$ and $-2537.9$, with successive ratios close to $3.5$. As a check of
%\eqref{eqn_hadamard}, the product over the first $K$ zeros at $x=1$ gives $4.8123,\ 4.8530,\ 4.85864,\ 4.85898$ for $K=22,30,40,50$, against $\E_\p(1)=4.85900$.
%\end{remark}

%\begin{problem}
%Describe the zeros of $\E_\p$. Numerically:
%(i) $|z_k|$ grows geometrically with ratio $\approx\varphi$; is $|z_k|\asymp\varphi^k$?
%(ii) There appear to be infinitely many negative real zeros, with ratio $\approx3.5$,
%and all other zeros seem to come in complex conjugate pairs; can this be proved?
%(iii) Can the comparison with the partial theta function be made rigorous?
%\end{problem}

\section{Padovan-binomial formula}

\begin{definition}\label{def_PBF}
The \emph{Padovan binomial polynomials} are
\[
  \B_n(a,b)=\sum_{k=0}^{n}\genfrac\{\}{0pt}{}{n}{k}_{\pp}\,a^kb^{n-k},\qquad n\ge0 .
\]
They are symmetric, $\B_n(a,b)=\B_n(b,a)$, and homogeneous,
$\B_n(\lambda a,\lambda b)=\lambda^n\B_n(a,b)$.
\end{definition}

\begin{theorem}[\textbf{Padovan binomial theorem}]
For all $a,b\in\mathbb C$,
\begin{equation}\label{eqn_PBT}
  \E_\p(ax)\,\E_\p(bx)=\sum_{n=0}^{\infty}\B_n(a,b)\,\frac{x^n}{\pp_n!}.
\end{equation}
Moreover $\D_\p^{(a)}\B_n(a,b)=\p_{n-1}\B_{n-1}(a,b)$, where $\D_\p^{(a)}$ acts on the variable $a$.
\end{theorem}
\begin{proof}
Multiplying the two series and using
$\padobinom{n}{k}_{\pp}$, the coefficient of $x^n$ is 
\begin{equation*}
\sum_k\frac{a^kb^{n-k}}{\pp_k!\,\pp_{n-k}!}
=\frac{\B_n(a,b)}{\pp_n!}.
\end{equation*}
The second claim is Theorem~\ref{theo_iden2} with $a_k=b^k$.
\end{proof}

\noindent 
For $n\ge2$, $\B_n(a,b)\ne(a+b)^n$: for instance 
\[
\B_2(a,b)=a^2+ab+b^2
\]
and
\[
\B_4(a,b)=a^4+2a^3b+2a^2b^2+2ab^3+b^4.
\]

\begin{theorem}[\textbf{Padovan--Newton identity}]
Let $\{\alpha,\beta,\gamma\}=\{\varphi,\phi,\overline{\phi}\}$. For all $a,b\in\mathbb C$ and $n\ge0$,
\begin{multline}\label{eqn_PNI}
  \p_n\,\B_{n+1}(a,b)=\p_n\Bigl[b\,\B_n(\alpha a,b)+a\,\B_n(a,\beta b)\Bigr]\\
  +\,c_\gamma\Bigl[\B_{n+1}(\gamma a,\gamma b)-\B_{n+1}(\gamma a,\beta b)-\B_{n+1}(\alpha a,\gamma b)+\B_{n+1}(\alpha a,\beta b)\Bigr].
\end{multline}
\end{theorem}
\begin{proof}
Let $f(x)=\E_\p(ax)$ and $g(x)=\E_\p(bx)$. By Theorem~\ref{theo_PDE}, $\D_\p f=a\E_\p(ax)$ and $\D_\p g=b\E_\p(bx)$. The product rule of Theorem~\ref{theo_GLR} (variant with $(\alpha,\beta,\gamma)$),
written with
$\gamma^3xD_{\gamma,\alpha}f\,D_{\gamma,\beta}g=\dfrac{c_\gamma}{x}\bigl(f(\gamma x)-f(\alpha x)\bigr)\bigl(g(\gamma x)-g(\beta x)\bigr)$,
gives
\begin{multline*}
  \D_\p(fg)=b\,\E_\p(\alpha a x)\E_\p(bx)+a\,\E_\p(ax)\E_\p(\beta b x)\\
  +\frac{c_\gamma}{x}\bigl(\E_\p(\gamma a x)-\E_\p(\alpha a x)\bigr)\bigl(\E_\p(\gamma b x)-\E_\p(\beta b x)\bigr).
\end{multline*}
Expand every product by Eq.(\ref{eqn_PBT}), with $(a,b)$ replaced by the appropriate pair. On the left, since $\D_\p x^{n+1}=\p_nx^n$,
\[
  \D_\p(fg)=\sum_{n\ge0}\p_n\,\B_{n+1}(a,b)\,\frac{x^n}{\pp_{n+1}!}.
\]
On the right, the coefficient of $x^n$ is
\begin{multline*}
  \frac{b\,\B_n(\alpha a,b)+a\,\B_n(a,\beta b)}{\pp_n!}\\
  +\frac{c_\gamma}{\pp_{n+1}!}\Bigl[\B_{n+1}(\gamma a,\gamma b)-\B_{n+1}(\gamma a,\beta b)-\B_{n+1}(\alpha a,\gamma b)+\B_{n+1}(\alpha a,\beta b)\Bigr].
\end{multline*}
Multiplying both coefficients by $\pp_{n+1}!=\p_n\pp_n!$ gives Eq.(\ref{eqn_PNI}).
\end{proof}

\begin{corollary}[\textbf{Padovan--Pascal rule}]
Let $\{\alpha,\beta,\gamma\}=\{\varphi,\phi,\overline{\phi}\}$, $N\ge1$ and $0\le k\le N$. Then
\begin{multline}\label{eqn_PPR}
  \padobinom{N}{k}_{\pp}\Bigl[\p_{N-1}-c_\gamma(\gamma^k-\alpha^k)(\gamma^{N-k}-\beta^{N-k})\Bigr]\\
  =\p_{N-1}\Biggl[\alpha^k\padobinom{N-1}{k}_{\pp}+\beta^{N-k}\padobinom{N-1}{k-1}_{\pp}\Biggr],
\end{multline}
and the bracket on the left equals $\alpha^k\p_{N-k-1}+\beta^{N-k}\p_{k-1}$. Hence, whenever this
quantity is nonzero,
\begin{equation}
  \padobinom{N}{k}_{\pp}=\p_{N-1}\,
  \frac{\alpha^k\padobinom{N-1}{k}_{\pp}+\beta^{N-k}\padobinom{N-1}{k-1}_{\pp}}
       {\alpha^k\p_{N-k-1}+\beta^{N-k}\p_{k-1}} .
\end{equation}
\end{corollary}
\begin{proof}
Take $n=N-1$ in Eq.(\ref{eqn_PNI}) and compare the coefficients of $a^kb^{N-k}$. Since $\B_N(\gamma a,\gamma b)$, $\B_N(\gamma a,\beta b)$, $\B_N(\alpha a,\gamma b)$, $\B_N(\alpha a,\beta b)$ have that coefficient equal to $\padobinom{N}{k}_{\pp}$ times $\gamma^N$, $\gamma^k\beta^{N-k}$, $\alpha^k\gamma^{N-k}$, $\alpha^k\beta^{N-k}$,
respectively, the second bracket contributes $\padobinom{N}{k}_{\pp}(\gamma^k-\alpha^k)(\gamma^{N-k}-\beta^{N-k})$, while the first
contributes $\p_{N-1}\bigl[\alpha^k\padobinom{N-1}{k}_{\pp}+\beta^{N-k}\padobinom{N-1}{k-1}_{\pp}\bigr]$.
This is Eq.(\ref{eqn_PPR}). For the second claim, the terms $\mu=\alpha$ and $\mu=\beta$ of
$\sum_\mu c_\mu(\mu^k-\alpha^k)(\mu^{N-k}-\beta^{N-k})$ vanish, so this sum equals
$c_\gamma(\gamma^k-\alpha^k)(\gamma^{N-k}-\beta^{N-k})$. Expanding it and using
$c_\varphi\varphi^s+c_\phi\phi^s+c_{\overline{\phi}}\overline{\phi}^s=\p_{s-1}$ and $c_\varphi+c_\phi+c_{\cphi}=0$,
\[
  c_\gamma(\gamma^k-\alpha^k)(\gamma^{N-k}-\beta^{N-k})=\p_{N-1}-\beta^{N-k}\p_{k-1}-\alpha^k\p_{N-k-1}.
\]
\end{proof}

\begin{remark}
For the Jackson $q$-derivative the product rule has no cross term, and the same argument gives the classical $q$-Pascal rule
$\qbinom{N}{k}_q=q^k\qbinom{N-1}{k}_q+\qbinom{N-1}{k-1}_q$.
For $\D_\p$, the cross term of Theorem~\ref{theo_GLR} is what produces the correction $c_\gamma(\gamma^k-\alpha^k)(\gamma^{N-k}-\beta^{N-k})$ in Eq.(\ref{eqn_PPR}).
\end{remark}

\begin{remark}
Coefficientwise, Eq.(\ref{eqn_PPR}) is equivalent to
$c_\varphi\varphi^N+c_\phi\phi^N+c_{\overline{\phi}}\overline{\phi}^N=\p_{N-1}$ together with the relations $\p_{N-1}\padobinom{N-1}{k}_{\pp}=\p_{N-k-1}\padobinom{N}{k}_{\pp}$ and $\p_{N-1}\padobinom{N-1}{k-1}_{\pp}=\p_{k-1}\padobinom{N}{k}_{\pp}$. Its interest
is structural: it shows how the three-point Leibniz rule replaces the two-term $q$-Pascal
rule.
\end{remark}

\section{Padovan trigonometric functions}

\begin{definition}\label{def_trigo}
The Padovan sine function is defined by
\begin{equation}
    \Sin_\p(x)=\sum_{n=0}^{\infty}(-1)^n\frac{x^{2n+1}}{\pp_{2n+1}!}.    
\end{equation}
Equally, the Padovan cosine function is defined by
\begin{equation}
    \Cos_\p(x)=\sum_{n=0}^{\infty}(-1)^n\frac{x^{2n}}{\pp_{2n}!}.    
\end{equation}
\end{definition}

\begin{theorem}
    \begin{equation}
        \E_\p(ix)=\Cos_\p(x)+i\Sin_\p(x).
    \end{equation}
\end{theorem}
\begin{proof} By Definition~\ref{def_exp-pado}, 
\[ \E_\p(ix) = \sum_{n=0}^{\infty} \frac{(ix)^n}{\pp_n!}. \] Separating the even and odd powers, we obtain 
\begin{align*} 
\E_\p(ix) &= \sum_{n=0}^{\infty} \frac{i^{2n}x^{2n}}{\pp_{2n}!} + \sum_{n=0}^{\infty} \frac{i^{2n+1}x^{2n+1}}{\pp_{2n+1}!}\\
&= \sum_{n=0}^{\infty} (-1)^n \frac{x^{2n}}{\pp_{2n}!} + i\sum_{n=0}^{\infty} (-1)^n \frac{x^{2n+1}}{\pp_{2n+1}!}.
\end{align*} 
By Definition~5, the two series on the right-hand side are $\Cos_\p(x)$ and $\Sin_\p(x)$, respectively. Hence 
\[ \E_\p(ix)=\Cos_\p(x) +i\Sin_\p(x).  \] 
\end{proof}

\begin{theorem}
    \begin{equation}
        \D_\p\Sin_\p(x)=\Cos_\p(x)\quad\text{and}\quad\D_\p\Cos_\p(x)=-\Sin_\p(x).
    \end{equation}
\end{theorem}
\begin{proof} 
Using Definition~\ref{def_trigo} and Theorem~\ref{theo_der_power}, we have 
\begin{align*} 
\D_\p\Sin_\p(x) &= \D_\p\left( \sum_{n=0}^{\infty} (-1)^n \frac{x^{2n+1}}{\pp_{2n+1}!} 
\right) 
= \sum_{n=0}^{\infty} (-1)^n \frac{\p_{2n}x^{2n}} {\pp_{2n+1}!}
=\Cos_\p(x).
\end{align*} 
Similarly, 
\begin{align*} 
\D_\p\Cos_\p(x) &= \D_\p\left( \sum_{n=0}^{\infty} (-1)^n \frac{x^{2n}} {\pp_{2n}!} \right)
= \sum_{n=1}^{\infty} (-1)^n \frac{\p_{2n-1}x^{2n-1}} {\pp_{2n}!}
= \sum_{n=1}^{\infty} (-1)^n \frac{x^{2n-1}} {\pp_{2n-1}!}\\
&= -\sum_{m=0}^{\infty} (-1)^m \frac{x^{2m+1}} {\pp_{2m+1}!} = -\Sin_\p(x).
\end{align*} 
Therefore, \[  D_P\operatorname{Sin}_P(x)=\operatorname{Cos}_P(x), \qquad D_P\operatorname{Cos}_P(x)=-\operatorname{Sin}_P(x).  \] \end{proof}

\begin{corollary}
    \begin{equation}
        \D_\p^2\Sin_\p(x)=-\Sin_\p(x)\quad\text{and}\quad\D_\p^2\Cos_\p(x)=-\Cos_\p(x).
    \end{equation}
Hence, the functions $\Sin_\p(x)$ and $\Cos_\p(x)$ are solutions of the equation
\begin{equation}
    \D_\p^2y+y=0.
\end{equation}
\end{corollary}

\section{Padovan Translation and Taylor Formula} 

\subsection{Padovan translation operator}

\begin{definition}\label{def_OpeT}
For $y\in\mathbb{C}$, the Padovan translation operator is defined by \[ \mathcal{T}^{\p}_{y} := \E_\p(y\D_\p) = \sum_{k=0}^{\infty} \frac{y^k\D_\p^k}{\pp_k!}. \] 
\end{definition}

\begin{theorem}\label{theo_Ope_Pow}
For all $n\geq0$,
    \begin{equation}
        \mathcal{T}^{\p}_yx^n=\B_n(x,y).
    \end{equation}
\end{theorem}
\begin{proof}
From Theorem \ref{theo_derN} and Definition \ref{def_PBF}
\begin{align*}
    \mathcal{T}^{\p}_yx^n=\sum_{k=0}^{\infty} \frac{y^k}{\pp_k!}\D_\p^kx^n=\sum_{k=0}^{n} \frac{y^k}{\pp_k!}\frac{\pp_n!}{\pp_{n-k}!}x^{n-k}=\B_n(x,y).
\end{align*}
\end{proof}

\begin{theorem}
    \begin{equation}
        \mathcal{T}^{\p}_y\E_\p(ax)=\E_\p(ax)\E_\p(ay).
    \end{equation}
\end{theorem}
\begin{proof}
From Definition \ref{def_OpeT}
    \begin{align*}
        \mathcal{T}^{\p}_y\E_\p(ax)&=\sum_{k=0}^{\infty} \frac{y^k\D_\p^k}{\pp_k!}\E_\p(ax)=\sum_{k=0}^{\infty} \frac{y^k\D_\p^k}{\pp_k!}a^k\E_\p(ax)=\E_\p(ax)\E_\p(ay).
    \end{align*}
\end{proof}

\subsection{Padovan-Taylor formula}

\begin{theorem}[\textbf{Padovan--Taylor formula}] 
Let $f$ be an analytic function for which the following series converges. Then 
\begin{equation} 
f(x\oplus_\p y) = \sum_{k=0}^{\infty} \frac{y^k}{\pp_k!} \D_\p^k f(x)  
\end{equation} where the Padovan addition $\oplus_P$ is defined umbrally by 
\begin{equation} 
(x\oplus_\p y)^n = \B_n(x,y) = \sum_{k=0}^n \padobinom{n}{k}_{\pp} x^{n-k}y^k. 
\end{equation} 
\end{theorem} 
\begin{proof} 
Since $f$ is analytic, let \(f(x)=\sum_{n=0}^{\infty}a_nx^n \) in its disk of convergence. By the linearity of the Padovan translation operator and Definition~\ref{def_OpeT}, \( \mathcal{T}_y^\p f(x) = \E_\p(y\D_\p)f(x) = \sum_{k=0}^{\infty} \frac{y^k}{\pp_k!}\D_\p^k f(x), \) whenever the resulting series converges. On the other hand, applying $\mathcal{T}_y^\p$ termwise to the power-series representation of $f$, we obtain \(\mathcal{T}_y^\p f(x) = \sum_{n=0}^{\infty}a_n\mathcal{T}_y^\p x^n. \) By Theorem~\ref{theo_Ope_Pow}, \(\mathcal{T}_y^\p x^n=\B_n(x,y). \) Therefore, 
\[ \mathcal{T}_y^\p f(x) = \sum_{n=0}^{\infty}a_n \B_n(x,y)=\sum_{n=0}^{\infty}a_n(x\oplus_\p y)^n=f(x\oplus_\p y.)
\] 
Combining both representations of $\mathcal{T}_y^\p f(x)$ yields 
\[ f(x\oplus_\p y) = \sum_{k=0}^{\infty} \frac{y^k}{\pp_k!}\D_\p^k f(x). 
\] 
\end{proof}

\subsection{Padovan-Maclaurin formula}

The Padovan--Taylor formula admits a particularly simple form when the expansion is taken at the origin. Indeed, from Definition~\ref{def_PBF}, \(\B_n(0,y)=y^n, \) and therefore \( (0\oplus_\p y)^n=y^n. \) Consequently, the Padovan translation leaves the ordinary monomial structure unchanged when its first argument is zero. 

\begin{theorem}[\textbf{Padovan--Maclaurin formula}] 
Let $f$ be analytic at the origin. Then 
\begin{equation} 
f(x) = \sum_{n=0}^{\infty} \frac{D_P^n f(0)}{\pp_n!}x^n 
\end{equation} 
throughout the disk of convergence of $f$. 
\end{theorem} 
\begin{proof} 
Taking $x=0$ and $y=x$ in the Padovan--Taylor formula gives 
\[f(x)=f(0\oplus_P x) = \sum_{n=0}^{\infty} \frac{x^n}{\pp_n!}\D_\p^n f(0). 
\]
\end{proof}

\begin{remark} 
The Padovan--Maclaurin formula can also be obtained directly. Indeed, if \(f(x)=\sum_{n=0}^{\infty}a_nx^n, \) then Theorem~\ref{theo_derN} gives \(\D_\p^k f(x) = \sum_{n=k}^{\infty} a_n \frac{\pp_n!}{\pp_{n-k}!} x^{n-k}. \) Evaluating at $x=0$ yields \(\D_\p^k f(0)=a_k\pp_k!, \) and consequently \( a_k=\frac{\D_\p^k f(0)}{\pp_k!}. \) 
\end{remark}

\begin{example} 
Since \( \D_\p^n\E_\p(\lambda x)=\lambda^n\E_\p(\lambda x) \) and $\E_\p(0)=1$, the Padovan--Maclaurin formula gives \[ \E_\p(\lambda x) = \sum_{n=0}^{\infty} \frac{\lambda^n x^n}{\pp_n!}, \] recovering Theorem~\ref{theo_PDE}. 
\end{example}

\begin{corollary}
Let $q(x)$ be a polynomial of degree $n$. Then 
\begin{equation} 
q(x) = \sum_{k=0}^{n} \frac{\D_\p^k q(0)} {\pp_k!}\,x^k . 
\end{equation} 
Moreover, \(\D_\p^k q(x)=0, \,k>n. \)
\end{corollary} 
\begin{proof} 
Since $q$ has degree $n$, it can be written as \( q(x)=\sum_{j=0}^{n}a_jx^j. \) By Theorem~\ref{theo_derN} \(\D_\p^k q(x) = \sum_{j=k}^{n} a_j \frac{\pp_j!} {\pp_{j-k}!} x^{j-k}. \) Evaluating at $x=0$, only the term $j=k$ remains, and hence \(\D_\p^k q(0)=a_k\pp_k!. \) Thus \(a_k= \D_\p^k q(0)/\pp_k!, \) and substitution into the polynomial expansion gives 
\[ q(x) = \sum_{k=0}^{n} \frac{\D_\p^k q(0)} {\pp_k!}x^k. \] 
Finally, Theorem~\ref{theo_derN} implies that $\D_\p^k x^j=0$ whenever $k>j$. Since $j\leq n$, it follows that \(\D_\p^k q(x)=0, \, k>n. \) \end{proof}

\section{Padovan-Appell Polynomials}

The preceding sections provide the ingredients required for a consistent Appell theory associated with the Padovan sequence. In particular, the shifted factorial \(\pp_n!=\p_0\p_1\cdots \p_{n-1}, \) the Padovan exponential function \[\E_\p(t)=\sum_{n=0}^{\infty}\frac{t^n}{\pp_n!}, \] and the lowering relation \( \D_\p x^n=\p_{n-1}x^{n-1} \) are mutually compatible. 

This is essential in the present setting. Indeed, the exponential function previously used in the Padovan literature is not an eigenfunction of the original Padovan derivative, as shown in Theorem~\ref{theo_uns_der}. Hence, an Appell-type construction based on that pair does not reflect the eigenfunction structure required by the corresponding Newton-type calculus. We now introduce the Padovan--Appell sequences naturally associated with the Padovan derivative developed in this paper.

\begin{definition}\label{def_Pado-Appell}
Let 
\begin{equation} 
\A_\p(t) = \sum_{n=0}^{\infty} a_n\frac{t^n}{\pp_n!}, \qquad a_0\neq0. \end{equation} 
A polynomial sequence 
\begin{equation} 
\{\lu_{n}^{\p}(x)\}_{n\geq0} 
\end{equation} 
is called a \emph{Padovan--Appell sequence} if its generating function is 
\begin{equation} 
\A_\p(t)\E_\p(tx) = \sum_{n=0}^{\infty} \lu_{n}^\p(x) \frac{t^n}{\pp_n!}.  
\end{equation}
\end{definition}

\begin{theorem}\label{theo_iden1}
For $n\geq0$, 
    \begin{align}\label{eqn_iden1}
        \lu^\p_{n}(x)=\sum_{k=0}^{n}\padobinom{n}{k}_{\pp}
        a_{k}x^{n-k}.
    \end{align}
\end{theorem}
\begin{proof}
From Definition \ref{def_Pado-Appell}
    \begin{align*}
        \A_{\p}(t)\E_{\p}(tx)&=\left(\sum_{n=0}^{\infty}a_{n}\frac{t^n}{\pp_n!}\right)\left(\sum_{n=0}^{\infty}\frac{x^nt^n}{\pp_n!}\right)\\
        &=\sum_{n=0}^{\infty}\left(\sum_{k=0}^{n}\padobinom{n}{k}_{\pp}a_{k}x^{n-k}\right)\frac{t^{n}}{\pp_n!}\\
        &=\sum_{n=0}^{\infty}\lu^\p_{n}(x)\frac{t^{n}}{\pp_n!}.
    \end{align*}
Comparison of coefficients gives \[ \lu_n^\p(x) = \sum_{k=0}^{n} \padobinom{n}{k}_{\pp} a_kx^{n-k}. \] Setting $x=0$ yields \[ \lu_n^\p(0)=a_n. \]
\end{proof}

The next theorem shows that the family $\{\lu^\p_{n}(x)\}$ retains the characteristic lowering property of Appell-type polynomials with respect to the Padovan derivative.
\begin{theorem}[Padovan--Appell lowering property]\label{theo_iden2}
For every $n\geq1$,
\begin{equation}
    \D_{\p}\lu^\p_{n}(x)=\p_{n-1}\lu_{n-1}^\p(x).
\end{equation}
\end{theorem}
\begin{proof}
Applying $\D_\p$ with respect to $x$ to the generating function gives 
\[ \D_\p\!\left(\A_\p(t)\E_\p(tx)\right) = \A_\p(t)\D_\p E_\p(tx). \] 
By Theorem~7, \[ \D_\p\E_\p(tx)=t\E_\p(tx). \] 
Therefore \[ \D_\p\!\left(\A_\p(t)\E_\p(tx)\right) = t\A_\p(t)\E_\p(tx). \] 
Using the generating function on both sides, 
\[ \sum_{n=0}^{\infty} \D_\p\lu_n^p(x) \frac{t^n}{\pp_n!} = \sum_{n=1}^{\infty} \lu_n^p(x) \frac{t^n}{\pp_{n-1}!}. \] 
Since \(\pp_n! = \p_{n-1}\pp_{n-1}!, \) comparison of coefficients gives 
\[ \D_\p \lu_n^\p(x) = \p_{n-1}\lu_{n-1}^\p(x). \]
\end{proof}

Iterating the previous relation leads to a closed expression for the higher-order Padovan derivatives.
\begin{theorem}\label{theo_iden3}
For $n \geqslant k$, the $k$-th Padovan derivative $\mathcal{D}_{\mathrm{P}}^{k}$ of $\mathrm{L}_n^{\mathrm{P}}(x)$ is
\begin{equation}
\mathcal{D}_{\mathrm{P}}^{k}\mathrm{L}_n^{\mathrm{P}}(x) = \frac{\widehat{\mathrm{P}}_n!}{\widehat{\mathrm{P}}_{n-k}!}\mathrm{L}_{n-k}^{\mathrm{P}}(x).
\end{equation}
\end{theorem}

\begin{theorem}[Characterization of Padovan--Appell sequences] 
Let $\{\lu_{n}^\p(x)\}_{n\geq0}$ be a polynomial sequence with $\deg \lu_{n}^\p=n$. Then the following statements are equivalent: 
\begin{enumerate} 
\item $\{\lu_{n}^\p(x)\}_{n\geq0}$ is a Padovan--Appell sequence; 
\item \[ \D_\p\lu_{n}^\p(x)=\p_{n-1}\lu_{n-1}^\p(x), \qquad n\geq1; \] 
\item \[ \lu_{n}^\p(x) = \sum_{k=0}^{n} \padobinom{n}{k}_{\pp} \lu_k^\p(0)x^{\,n-k}.  \] 
\end{enumerate} 
\end{theorem}
\begin{proof} 
The implication $(1)\Rightarrow(2)$ follows from the Padovan--Appell lowering theorem. Assume $(2)$. By the Padovan--Maclaurin formula for polynomials and from Theorem \ref{theo_iden3}, 
\[ \lu_n^\p(x) = \sum_{j=0}^{n} \frac{\D_\p^j\lu_n^\p(0)} {\pp_j!}x^j. \] 
Hence 
\[ \lu_n^\p(x) = \sum_{j=0}^{n} \frac{\pp_n!} {\pp_j!\pp_{n-j}!} \lu_{n-j}^\p(0)x^j. \] 
Replacing $j$ by $n-k$ yields
\[
\mathrm{L}_n^{\mathrm{P}}(x) = \sum_{k=0}^{n} \left\{ \begin{matrix} n \\ k \end{matrix} \right\}_{\widehat{\mathrm{P}}} \mathrm{L}_k^{\mathrm{P}}(0)x^{n-k}.
\]
Thus $(2) \Rightarrow (3)$. Finally, assume $(3)$ and put $a_k = \mathrm{L}_k^{\mathrm{P}}(0)$. Multiplying by $t^n/\widehat{\mathrm{P}}_n!$ and summing over $n \geqslant 0$ gives
\[
\sum_{n=0}^{\infty} \mathrm{L}_n^{\mathrm{P}}(x)\frac{t^n}{\widehat{\mathrm{P}}_n!} = \left(\sum_{k=0}^{\infty} a_k \frac{t^k}{\widehat{\mathrm{P}}_k!}\right)\left(\sum_{j=0}^{\infty} x^j \frac{t^j}{\widehat{\mathrm{P}}_j!}\right).
\]
Therefore
\[
\sum_{n=0}^{\infty} \mathrm{L}_n^{\mathrm{P}}(x)\frac{t^n}{\widehat{\mathrm{P}}_n!} = \mathcal{A}_{\mathrm{P}}(t)\mathrm{E}_{\mathrm{P}}(tx),
\]
which proves $(3) \Rightarrow (1)$.
\end{proof}

\begin{remark} 
The preceding characterization clarifies the distinction between the Padovan--Appell construction developed here and constructions based on the original Padovan derivative. In the present framework, the generating function, the lowering operator, the Padovan factorial and the Padovan exponential are consequences of a single compatible Newton-type structure. In particular, the lowering relation follows from the eigenfunction identity \[ \D_\p\E_\p(tx)=t\E_\p(tx), \] rather than being imposed independently. 
\end{remark}

\section{Conclusions} 
The Padovan derivative introduced in the literature is not compatible with its associated exponential function, since the latter is not an eigenfunction of the operator. To overcome this difficulty, we introduced a Newton-type Padovan derivative based on the spectral representation of Padovan numbers. The resulting operator annihilates constants naturally and admits the Padovan exponential function as its eigenfunction. Within this framework, we obtained a three-point Leibniz rule, reciprocal and quotient identities, an associated Padovan translation operator, Padovan-Taylor and Padovan-Maclaurin formulas, Padovan trigonometric functions, and a coherent theory of Padovan-Appell polynomials. These results show that the Padovan sequence supports a consistent Newton-type calculus whose algebraic and analytic properties differ substantially from those of ordinary and $q$-calculus.


\begin{thebibliography}{99}

\bibitem{jackson1}
{Jackson F.H., }
{On $q$-functions and a certain difference operator. Trans. Roy. Soc. Edin., \textbf{46},253-281 (1908)}

\bibitem{kac}
{Kac V. and Pokman C.,}
{Quantum Calculus, Universitext, Springer-Verlag, 2002 }

\bibitem{orozco}
R. Orozco, 
The $U$-Derivative Associated with Linear Recurrence Sequences, 
arXiv:2610.20593, 2026.

\bibitem{orhan}
O. Diskaya, H. Menken,
Bernoulli-Padovan polynomials and Pado-Bernoulli matrices, 
Maejo Int. J. Sci. Technol. \textbf{17}(1), 55--67, 2023.

\bibitem{falcon}
S. Falcon, 
On a Generalization of the Padovan Numbers. 
Journal of Advances in Mathematics and Computer Science, \textbf{39}, 54--64, 2024.

\bibitem{roman}
S. Roman,
The Umbral Calculus, Academic Press, 1984.

\bibitem{rota}
G. C. Rota and S. Roman,
Finite Operator Calculus, Academic Press, 1975.

\bibitem{boas}
R. P. Boas,
Entire Functions, Academic Press, 1954.

\bibitem{ward}
{Ward. M.,}
{A calculus of sequences, Am. J. Math. \textbf{58}(1936) 255-266.}

\end{thebibliography}
\end{document}